\documentclass[svgnames]{amsart}
\usepackage[english]{babel}
\usepackage[utf8]{inputenc}

\usepackage{hyperref}
\usepackage[nameinlink]{cleveref}
\usepackage{comment}

\usepackage{amssymb, amsfonts, amsmath, amsthm, amscd, amsxtra, latexsym, mathabx, mathtools, enumitem}
\usepackage{tikz}\usetikzlibrary{cd}
\usepackage{epigraph}

\theoremstyle{plain}
\newtheorem{thm}{Theorem}[section] 
\newtheorem{lem}[thm]{Lemma} 
\AddToHook{env/lem/begin}{\crefalias{thm}{lem}}
\newtheorem{claim}[thm]{Claim}
\AddToHook{env/claim/begin}{\crefalias{thm}{claim}}
\newenvironment{claimproof}{\begin{proof}}{\end{proof}}
\newtheorem{prop}[thm]{Proposition}
\AddToHook{env/prop/begin}{\crefalias{thm}{prop}}
\newtheorem{cor}[thm]{Corollary}
\AddToHook{env/cor/begin}{\crefalias{thm}{cor}}

\newtheorem{thmintro}{Theorem}

\newtheorem{corintro}[thmintro]{Corollary}
\AddToHook{env/corintro/begin}{\crefalias{thmintro}{corintro}}

\AddToHook{env/questintro/begin}{\crefalias{thmintro}{questintro}}

\AddToHook{env/remintro/begin}{\crefalias{thmintro}{remintro}}
\newtheorem{propintro}[thmintro]{Proposition}

\theoremstyle{definition}
\newtheorem{defn}[thm]{Definition}
\AddToHook{env/defn/begin}{\crefalias{thm}{defn}}

\AddToHook{env/notation/begin}{\crefalias{thm}{notation}}
\newtheorem{rem}[thm]{Remark}
\AddToHook{env/rem/begin}{\crefalias{thm}{rem}}
\newtheorem{ex}[thm]{Example}
\AddToHook{env/ex/begin}{\crefalias{thm}{ex}}

\AddToHook{env/construction/begin}{\crefalias{thm}{construction}}

\DeclareMathOperator{\dom}{dom}

\DeclareMathOperator{\FIM}{FIM}
\DeclareMathOperator{\F}{F}
\DeclareMathOperator{\fis}{\operatorname{FIS}}
\DeclareMathOperator{\Inv}{Inv}
\DeclareMathOperator{\Gp}{Gp}
\DeclareMathOperator{\Cay}{Cay}

\DeclareMathOperator{\MT}{MT}

\newcommand{\idemp}[1]{\operatorname{E}(#1)}

\newcommand{\N}{\mathbb N}

\renewcommand{\phi}{\varphi}

\renewcommand{\S}{Schützenberger }
\renewcommand{\setminus}{\smallsetminus}

\newcommand{\Z}{\mathbb Z}

\usepackage{xtab}
\usepackage{xr-hyper}
\usepackage{cleveref}

\newcounter{fcomments}

\newcommand{\gscomm}[1]{\textbf{\color{blue}(F\arabic{fcomments})} \marginpar{\scriptsize\raggedright\textbf{\color{blue}(F\arabic{fcomments})GS: }#1}
\addtocounter{fcomments}{1}}

\title{Ping-Pong lemma for inverse monoids}
\author[J.~Dual\'{e}, L.~Richardson, G.~Sartori, T.~Shlomovich, F.~Tesolin]{John Dual\'{e} \and Lorna Richardson \and Giovanni Sartori \and Talia Shlomovich \and Francesco Tesolin}

\begin{document}
\begin{abstract}
We prove a version of the ping-pong lemma for inverse semigroups, and obtain a complete characterisation of those semigroups satisfying its hypotheses. We prove a version of the Tits alternative for hyperbolic inverse monoids. To conclude, we give an application of our ping-pong lemma to the Cuntz inverse monoid.
\end{abstract}
\maketitle

\setcounter{tocdepth}{1}
\tableofcontents

\section*{Introduction}

\subsection*{Motivation}

Following the successful techniques of geometric group theory, the study of the geometry and dynamics of inverse semigroups has seen recent growing interest \cite{Gray2019AlgorithmicPO,mullerschupp,NM,MangioniTesolin}. Ideally, we think of inverse semigroups as a way to encode partial symmetries of a space, analogously to the way we think of groups as a way to encode full symmetries. As such, the programme of geometric inverse semigroup theory consists of studying semigroup actions by partial isometries in order to translate dynamic properties of the action into algebraic properties of the semigroup.

In group theory, one of the best known examples of such a connection goes under the name of the ping-pong lemma and dates back to work of Fricke and Klein \cite{FrickeKlein}. Given an action of a group on a set, the ping-pong lemma is a dynamical condition showing that specific elements generate a free subgroup. A notable application of this result is as a key technical tool to show that certain groups (or classes thereof) satisfy the Tits alternative~\cite{TITS1972250}.

\subsection*{Statement of results}

In our paper, we prove a version of the ping-pong lemma for inverse semigroups.

\begin{propintro}[Proposition \ref{prop:pingPongLemma}]
    \label{propintro:pingPongLemma}
    Let $S$ be an inverse semigroup, let $r\in\N_{\ge2}$ and let $\{s_1,\dots,s_r\}$ be a generating set for $S$. Assume that $S$ acts by partial bijections on a set $Y$ and that there are non-empty subsets $A_1,\dots,A_r\subseteq Y$ satisfying the following properties:
    \begin{enumerate}
        \item for all distinct $i,j\in\{1,\dots,r\}$, $A_i \cap A_j = \emptyset$;
        \item for all $k\in\Z\setminus\{0\}$ and distinct $i,j\in\{1,\dots,r\}$, $s_i^k\cdot A_j \subseteq A_i$;
        \item for all idempotents $e$ of $S$ and $i\in\{1,\dots,r\}$, $e\cdot  A_i \neq \emptyset$.
    \end{enumerate}
    Then the surjective homomorphism $\varphi\colon \operatorname{FIS}(x_1,\dots, x_r)\to S$ induced by $\varphi(x_i)=s_i$ is idempotent-pure.
    Moreover, if $S$ is a monoid, then the surjective (monoid) homomorphism
    $\phi\colon\FIM(x_1,\dots,x_n)\to S$ induced by $\phi(x_i)=s_i$ is idempotent-pure.
\end{propintro}

A homomorphism is said to be \emph{idempotent-pure} if no non-idempotent elements are mapped to idempotents. In particular, idempotent-pure quotients do not change the maximal group image of an inverse semigroup. One should note that when $S$ is a group, we recover the classical formulation of the ping-pong lemma for groups \cite[Lemma III.$\Gamma$.3.19]{bridson1999metric}.\par 

In addition, we obtain a complete characterisation of those semigroups satisfying the hypotheses of Proposition~\ref{propintro:pingPongLemma}.

\begin{corintro}[Proposition~\ref{prop: P-P tfae}]
    \label{corintro:pingPongTfae}
	Let $S$ be an inverse monoid with generating set $X = \{s_1,\dots,s_r\}$, for $r \in \mathbb{N}_{\geq 2}$. The following are equivalent:
	\begin{enumerate}
		\item $S$ satisfies the conditions of Proposition~\ref{propintro:pingPongLemma} with the generating set $X$.
		\item The surjective homomorphism $\phi\colon \FIM(x_1, \dots, x_{r}) \to  S$ induced by $\phi(x_i)= s_i$ is idempotent-pure.
			In particular, $S$ is $F$-inverse.
		\item The maximal group image of $S$ is isomorphic to $\F_r$, freely generated by the congruence classes of $\{s_1,\dots,s_r\}$. 
	\end{enumerate}
    Moreover, any of the three (equivalent) conditions imply that all \S graphs of $S$ with respect to $X$ are trees.
\end{corintro}

The collection of the \emph{Schützenberger} graphs of $S$, one for each idempotent, plays the role of the Cayley graph in the case of groups, and is a major object of the geometric analysis of inverse semigroups. For instance, inverse monoids with the property of having all \S graphs isomorphic to trees enjoy good algorithmic properties, such as solvable word problem~\cite{Gray2019AlgorithmicPO}. \par

Unlike the group-theoretic version of the ping-pong lemma, the conclusion of Proposition~\ref{propintro:pingPongLemma} does not provide that $S$ is a free inverse semigroup. Nevertheless, if $S$ is a monoid, then it is the free object of a suitable subcategory of the category of inverse monoids and monoid homomorphisms. We refer to Theorem~\ref{prop: univ. property} for the precise definition of the category~$\mathcal C$.

\begin{thmintro}[Theorem~\ref{prop: univ. property}]\label{thmintro: free property}
    Let $M$ be an inverse monoid that satisfies the hypotheses of Proposition~\ref{propintro:pingPongLemma} with generating set $X\subseteq M$; there exists a subcategory $\mathcal C$ of the category of inverse monoids and monoid homomorphisms such that $M$ is the free object of $\mathcal C$. More explicitly, for every $N\in\mathcal C$ and every set-theoretic map $f\colon X\to N$ there exists a unique inverse monoid homomorphism $\phi\colon M\to N$ such that $\phi|_X=f$. 
\end{thmintro}
Our proof of \Cref{thmintro: free property} uses an explicit normal form for elements of such monoids, based on the Munn representation theorem for the free inverse monoid. This gives an alternative proof of the McAlister representation theorem \cite{mcalister1974groups} for $E$-unitary inverse monoids in the case where the monoid is finitely generated and the maximal group image is free.

\subsection*{A Tits alternative for hyperbolic inverse monoids} Hyperbolic metric spaces (sometimes called $\delta$-hyperbolic or Gromov-hyperbolic) were introduced by Gromov as a generalisation of hyperbolic manifolds~\cite{gromov1987hyperbolic}. Hyperbolic groups, namely those that act geometrically on a hyperbolic space, have been intensively studied, as it turns out that a purely geometric notion such as hyperbolicity guarantees strong algebraic and algorithmic properties of the group~\cite{bestvina2023groups}.\par  In the literature, several generalisations of hyperbolicity for semigroups have been proposed \cite{duncan2004word,fountain2004hyperbolic}; we will adopt the geometric perspective. A finitely generated inverse monoid $S$ is hyperbolic if it admits a finite generating set $G\subseteq S$ such that all \S graphs of $S$ with respect to $G$ are hyperbolic, with uniform hyperbolicity constant. \par 
We use Proposition~\ref{propintro:pingPongLemma} to derive a version of the Tits alternative for $E$-unitary hyperbolic inverse monoids.

\begin{thmintro}[Theorem~\ref{thm: mini-tits isg}]
    \label{thmintro:miniTitsInvSemiGrp}
    Let $S$ be an $E$-unitary hyperbolic inverse monoid and let $s,t\in S$ be elements of infinite order, that is, no proper powers of $s$ and $t$ are idempotent. Then one of the following hold:
     \begin{enumerate}
        \item the maximal group image of the inverse submonoid $\langle s,t\rangle_S$ generated by $s$ and $t$ is virtually $\mathbb{Z}$, or
	\item there exist $m,n\in \mathbb{N}$ such that the surjective homomorphism
        \[\phi \colon\FIM(a,b) \to \langle s^n,t^m\rangle_S\]
	defined by $\phi(a) = s^{n}$ and $\phi(b) = t^{m}$ is idempotent-pure.
    \end{enumerate}
\end{thmintro}

Theorem~\ref{thmintro:miniTitsInvSemiGrp} is the analogue of a well-known strong version of the Tits alternative satisfied by hyperbolic groups: for each pair of infinite-order elements, sufficiently large powers generate either an infinite cyclic subgroup or a non-abelian free subgroup~\cite[Theorem 8.3.13]{loh2017geometric}. 

\subsection*{An application to the Cuntz inverse monoid}

In Section~\ref{sec:Cuntz} we demonstrate another application of our ping-pong lemma: as in the group case, it can be used to find explicit `free' inverse submonoids of certain monoids. We show this in the case of the Cuntz inverse monoids $C_n$. 

\begin{corintro}[\Cref{cor:non-E-unitary}]
    \label{corintro:cuntz}
    For $n\geq 2$, there exists a submonoid of $C_n$ which is an idempotent-pure quotient of $\FIM_2$.
\end{corintro}

These monoids have a strong connection to the Higman-Thompson groups $V_n$: $V_n$ arises as a group of automorphisms of the boundary of the rooted $n$-valent tree, while the Cuntz monoid $C_n$ arises as a monoid of partial automorphisms of the same space.
In fact, $V_n$ is the group of units of $C_n$ \cite[Proposition~3.1]{stone}. \par

First introduced by Richard J. Thompson in the 1960s, Thompson's group $V$ and its generalisations show up across geometric group theory, and are also widely studied in connection with operator algebras, groupoid theory, knot theory, and cryptography (amongst other things) \cite{cannon1996introductory,NekrashevychCUNTZPIMSNER,JonesFT,ShpilrainUshakov}. The groups $V_n$ are known to contain the free group of every rank \cite{BleakSalazarDiaz}, and our aim is to show that similar results hold in the inverse monoid case.\par
It should be noted that, whereas the explicit submonoid provided in the proof of \Cref{corintro:cuntz} is $E$-unitary in view of \Cref{corintro:pingPongTfae}, the monoid $C_n$ itself is not $E$-unitary since it contains a zero element.

\subsection*{Organisation of the paper}
In \Cref{sec:background}, we recall the basics of inverse semigroups, as well as the key properties of being \(E\)-unitary and \(F\)-inverse. 
This leads us to our main result, the ping-pong lemma, which we explore in \Cref{sec:ping-pong}.
In \Cref{sec:p-theorem}, we represent inverse monoids satisfying the conditions of the ping-pong lemma as \(P\)-semigroups of McAlister triples, and prove that such monoids are free in suitable subcategories of the category of inverse monoids.
In \Cref{sec:hyp-inv-monoids}, we demonstrate an application of our ping-pong result to a formulation of the Tits alternative for $E$-unitary hyperbolic inverse monoids. 
Finally, in \Cref{sec:Cuntz} we apply our ping-pong lemma to find an idempotent-pure quotient of $\FIM_2$ as a submonoid of the Cuntz inverse monoid.
\subsection*{Acknowledgements}
Work on this project began during a retreat in May 2026 organised by the UKRI Centre for Doctoral Training in Algebra, Geometry and Quantum Fields (AGQ CDT), and we thank them for this opportunity. We also extend thanks to Alex Levine for introducing us to the work of Meakin and Margolis, as well as to Jim Belk and Mark Lawson for proving helpful feedback on an earlier version of this preprint. Lastly, we would like to thank Nóra Szakács for sharing her expertise and allowing us to use \Cref{lem:hyp-max-grp-img}. The authors are supported by the UKRI grant number EP/Y035232/1. 

\subsection*{AI statement}
The authors did not use generative AI tools in the research or preparation of this manuscript. The only use of AI tools was for locating references, however all references have been independently verified by the authors.

\section{Background on inverse semigroups}
\label{sec:background}
We review standard background knowledge of inverse semigroups. For further details, see Lawson \cite[Chapter~1--5]{LawsonBook}.

\begin{defn}[Inverse semigroup, inverse monoid]
    \label{def:invSemiGrp}
    Let $S$ be a semigroup.
    \begin{enumerate}
        \item $S$ is said to be an \emph{inverse semigroup} if, for every element $s \in S$, there exists a unique $s^{-1} \in S$ satisfying $ss^{-1}s = s$ and $s^{-1}ss^{-1} = s^{-1}$.
        \item Moreover, if $S$ contains an element $1$ such that, for all $s\in S$, $s = 1s = s 1$, then we call $S$ an \emph{inverse monoid}. 
    \end{enumerate}
\end{defn}

An element $e \in S$ is called an \emph{idempotent}
if $ee=e$. The set of idempotents in $S$ is denoted by $\operatorname{E}(S)$, and we recall the important fact that idempotents commute.
For each element $s \in S$ we denote two idempotents, $\mathbf{d}(s) = s^{-1}s$ and $\mathbf{r}(s) = ss^{-1}$.
There is a natural partial order on inverse semigroups given by $s \preceq t $ if $s = te$ for some idempotent $e \in \operatorname{E}(S)$.
For every idempotent $e$ and element $s$ there exist idempotents $f$ and $f'$ such that $es=sf$ and $se=f's$.

\begin{ex}[monoid of partial bijections]
    Let $Y$ be a set and denote by $\mathcal I (Y)$ the set of \emph{partial bijections} of $Y$, that is, bijections between subsets of $Y$. Then $\mathcal I (Y)$ is an inverse monoid when endowed with partial function composition, restricting the functions to the subset on which composition is well defined.\par
    The monoid of partial bijections plays the role of the symmetric group on a set, and every inverse monoid can be embedded in the monoid of partial bijections on some set~\cite{Vagner1952GeneralizedGroups,preston1954representations}. 
\end{ex}

It is often important to know the largest homomorphic group image of an inverse semigroup $S$. Equivalently, we want to know the minimum
congruence $\sigma $ on $S$ such that $S/ \sigma $ is a group. For this, we define $(s,t) \in \sigma $ if there exists $a \in S$ such that $a \preceq s,t$
and denote by $\sigma^{\natural}\colon S \to S/ \sigma$ the corresponding surjection. The classes in $S/ \sigma $ are denoted by $\sigma(s)$.
We call $\sigma$ the \emph{minimum group
congruence} and $S/\sigma$ the \emph{maximal group image}.

An inverse semigroup is called \emph{$E$-unitary} if for any element $s$ and idempotent $e$, $es\in \operatorname{E}(S)$ if and only if $s$ is idempotent. Equivalently, $S$ is $E$-unitary if all idempotents belong to the same $\sigma$-class. 
We say an inverse monoid  $S$ is \emph{$F$-inverse} if each $\sigma $-class contains a maximal element with respect to the partial order on $S$. 
In particular, if an inverse monoid is $F$-inverse then it is $E$-unitary, 
\cite[Lemma 5.8.3]{LawsonBook}. \par
A \emph{(left) action} of an inverse semigroup $S$ on a set
$Y$ is a homomorphism $\alpha\colon S \to \mathcal{I}(Y)$. We denote $s \cdot y \coloneqq \alpha_{s}(y)$ where
$y \in \dom \alpha_{s}$. Note that for all $y \in \dom \alpha_{st}$,
we have $s\cdot (t \cdot y) = st \cdot y$.
Given a subset $A \subseteq Y$ and an element $s \in S$, we denote the action on \(A\) by $s \cdot A = \{ s \cdot a: a \in \dom \alpha_{s} \cap A\}$. Note
the set \(s \cdot A\) may be empty even when \(A\) is non-empty as a subset of \(Y\).

\begin{defn}[Free inverse semigroup]
    Let $X$ be a set; the \emph{free inverse semigroup} on $X$ consists of an inverse semigroup $\fis (X)$ together with an injective map $i\colon X \to \fis (X)$ satisfying the following universal property: for every inverse semigroup $S$ and every map $\theta\colon X \to S$ there exists a unique semigroup homomorphism $\bar\theta\colon\fis (X)\to S$ such that $\bar\theta\circ i = \theta$.  \par
    Likewise, we define the \emph{free inverse monoid} $\FIM (X)$.
\end{defn}

 For the sake of light notation, we will drop the explicit dependency on the map~$i$. For every set~$X$, the free inverse semigroup on~$X$ exists and is unique up to isomorphism~\cite{mcalister1968homomorphism}. If $X=\{x_1,\dots, x_r\}$, we write $\fis (x_1,\dots, x_r)$ in place of $\fis (\{x_1,\dots,x_r\})$. Since the isomorphism class of $\fis (x_1,\dots, x_r)$ only depends on~$r$, we denote by $\fis_r$ `the' free inverse semigroup of rank~$r$. The definition of the free inverse monoid $\FIM_r$ of rank~$r$ is analogous. \par

An explicit description of $\fis(X)$ can be given, where the 
elements are equivalence classes of finite words in $X \cup X^{-1}$. The following normal form tells us when two words are in the same equivalence class.

\begin{thm}[Schein normal form, {\cite[Proposition~5.5.10]{LawsonBook}}]

\label{thm:normalFormFIS}
    Any finite word $w$ of the set $X \cup X^{-1}$ is equivalent in $\fis(X)$ to a word of the form
\[
	(a_1a_1^{-1})(a_2a_2^{-1})\cdots (a_{n}a_{n}^{-1}) a
\]
such that the following conditions hold:
\begin{enumerate}
\item All $a_{i}$ and $a$ are freely reduced words; 
\item the set $ \{a_{1}, \dots, a_{n}\}$ is prefix-incomparable, i.e. none of the \(a_i\) are prefixes of each other;
\item the word $a$ is a prefix of at least one of the $a_{i}$. 
\end{enumerate}
We call $(a_1a_1^{-1})(a_2a_2^{-1})\cdots (a_{n}a_{n}^{-1}) a$ the \emph{Schein normal form} of the word~$w$.
\end{thm}

The set $ \{a_{1}, \dots, a_{n}\}$ is called the \emph{components} of $w$ and $a$ the \emph{root} of $w$. Note that the root of $w$ is the free reduction of $w$.
Since idempotents commute, we will say that a (freely) reduced word of $X \cup X^{-1}$ is a prefix of $w \in \fis(X)$ if it is a prefix of one of the components of $w$. 
Furthermore, the free inverse monoid, $\FIM(X)$, can be described explicitly as $\fis(X)$ with an identity element $1$ adjoined.
This strong similarity between their structures allows us to use almost identical proofs in our statements in \Cref{sec:ping-pong}.

\begin{lem}[{\cite[Lemma~5.5.12]{LawsonBook}}]
	A pair of words $w$ and $v$  in $X$ are equivalent in $\FIM(X)$ if and only if their set of components agree
	and their roots agree. Moreover, $w$ is an idempotent if and only if its root is the empty word.
\end{lem}

\begin{lem}[{\cite[Proposition~5.5.6]{LawsonBook}}]
\label{lem: free group}
	Let $X$ be a non-empty set.
    Then, $\FIM(X)/\sigma $ is isomorphic to the free group on $X$.
	Moreover, let $u $ and $v $  be words in $X \cup X^{-1}$; then
	$\sigma(u) = \sigma(v) $ if and only if $u $ and $v $ have the same root. 
\end{lem}

\begin{lem}[{\cite[Proposition~5.5.23, 5.5.24]{LawsonBook}}]
\label{lem:properties-of-fim}
	The free inverse monoid on $X$ is $E$-unitary and $F$-inverse.
\end{lem}

An inverse semigroup $S$ is \emph{generated} by a subset $X$ when every element can be written as 
the composition of a finite set of elements of $X \cup X^{-1}$. Hence, the set $X$ is in fact a generating set of $\fis (X)$ as an inverse semigroup.
By the universal property of the free inverse semigroup, we can equivalently say $S$ is generated by $X$
when there exists a surjective homomorphism from
$\fis(X)$ to $S$. The analogous result holds if $S$ is an inverse monoid, and moreover 
we say $S$ has a \emph{presentation} $\operatorname{Inv} \langle X \mid R \rangle $ if $S \cong \FIM(X)/ \langle R \rangle$ where
$ \langle R \rangle $ is the smallest congruence of $\FIM(X)$ generated by the relations in $R$. We denote a group presentation by
$\operatorname{Gp} \langle X \mid R \rangle$. We recall how the inverse monoid presentation relates to the maximal group
image presentation.

\begin{lem}[{\cite[Lemma~1.3]{margolis1993inverse}}]
	If $S = \Inv \langle X \mid R \rangle$ is an inverse monoid, then $S/ \sigma \cong \Gp \langle X \mid R \rangle$.
\end{lem} 

\begin{defn}[Idempotent-pure]
A homomorphism of inverse monoids $\theta\colon S \to T$  is called \emph{idempotent-pure} if, for every $s\in S$, $\theta(s) \in \idemp T$ 
implies $s \in \operatorname{E}(S)$.
\end{defn}

\begin{lem} [{\cite[Lemma~6.1.4, Lem~6.1.6]{LawsonBook}}]
\label{lem: idemp-pure homo}
	Let $\theta\colon S \to  T$ be an idempotent-pure surjective homomorphism between inverse semigroups.
	\begin{enumerate}
		\item If $S$ is $E$-unitary, then $T$ is $E$-unitary.
		\item Suppose that $S$ and $T$ are both monoids. If $S$ is an $F$-inverse monoid
			then $T$ is an $F$-inverse monoid.
		\item If $S$ is $E$-unitary then $\theta$ induces a group isomorphism between the maximal group images of $S$ and $T$.
	\end{enumerate}
\end{lem}

\subsection{Geometry of inverse semigroups} We recall the definition of \S graphs, as introduced by Margolis--Meakin \cite[Section~1]{margolis1993inverse}.

\begin{defn}[\S graph]
If $X$ is a finite generating set for $S$ then for each $e \in \operatorname{E}(S)$ we can define the \emph{\S graph} of $S$ at $e$, denoted $S \Gamma(e)$. This is the simplicial graph with vertex set given by the set of $s \in S$ such that $\mathbf{r}(s) = e$, and there exists an edge between $s $ and $t$ labelled by $x \in X \cup X^{-1}$ whenever $t = sx$. 
\end{defn}

Because $X$ is a generating set for $S$, each of the $S\Gamma(e)$ is a connected graph. Moreover, if $t=sx$ for some $x\in X\cup X^{-1}$, then $s=tx^{-1}$~\cite[Lemma~1.8]{MangioniTesolin}; hence we may think of the edge $\{s,t\}$ as being labelled by $x$ or $x^{-1}$, equivalently. \par
When $S$ is a group, there is a unique idempotent, and thus a single \S graph, which is called the \emph{Cayley graph}, denoted $\Cay(S,X)$ or $\Cay(S)$ when the dependance on the generating set is clear. \par

We shall view \S graphs as metric graphs, where each edge is assigned unit length.

\begin{rem}
    From the geometric point of view, the collection of \S graphs of an inverse semigroup naturally carries the structure of a \emph{presheaf} of metric spaces~\cite{MangioniTesolin}. However, we will not need to follow this approach in this paper.
\end{rem}

Recall that if $S$ is generated by the set $ \{s_1, \dots, s_{r }\}$, then the maximal group image $S/\sigma $ is generated (as a group) by
$ \{ \sigma(s_1), \dots, \sigma(s_{r})\}$. Furthermore, by restricting to each \S graph, the map
$\sigma^{\natural}\colon S \to S/\sigma$ defines graph morphisms $\sigma_{e}^{\natural}\colon S \Gamma(e) \to \Cay( S/ \sigma)$ for all $e \in \operatorname{E}(S)$.
Here, the label of an edge in the Cayley graph corresponds to the image of the labels of each Sch\"{u}tzenberger graph under~\(\sigma\).

A useful result is given by the below lemma for inverse monoids, where an idempotent-pure homomorphism \(\phi\colon \mathrm{FIM}(X) \to S\) allows for a characterisation of Sch\"{u}tzenberger graphs as trees.
\begin{lem}[{\cite[Lemma 1.6]{margolis1993inverse}}] \label{lem:Meakin trees}
	Let $S$ be an inverse monoid and \\$X = \{x_1, \cdots x_{r}\}$ a finite set such that there exists a surjective homomorphism
	\\$\phi\colon \FIM(X) \to S$. The following are equivalent:
	\begin{enumerate}
        \item The homomorphism $\phi\colon \FIM(X) \to S$ is idempotent-pure.
		\item $S$ has a presentation $\Inv \langle X \mid R \rangle $ where $$R = \{ (e, f) : e,f\in \operatorname{E(\FIM(X))}, \phi(e)=\phi(f)\}.$$
		\item Every Schützenberger graph of $S$, with respect to the generating set $ \{\phi(x_1), \dots, \phi(x_{r})\}$, is a tree.
	\end{enumerate}
\end{lem}

\section{Ping-pong lemma for inverse semigroups}

\label{sec:ping-pong}
Let $S$ be a finitely-generated inverse semigroup; we will give a dynamical criterion to determine when $S$ arises as an idempotent-pure quotient of a free inverse semigroup.

\begin{prop}
\label{prop:pingPongLemma}
    Let $S$ be an inverse semigroup, let $r\in\N_{\ge2}$ and let $\{s_1,\dots,s_r\}$ be a generating set for $S$. Assume that $S$ acts by partial bijections on a set $Y$, that is there is a homomorphism $S \to \mathcal{I}(Y)$, and there are non-empty subsets $A_1,\dots,A_r\subseteq Y$ satisfying the following properties:
    \begin{enumerate}
        \item for all distinct $i,j\in\{1,\dots,r\}$, $A_i \cap A_j = \emptyset$;
        \item for all $k\in\Z\setminus\{0\}$ and distinct $i,j\in\{1,\dots,r\}$, $s_i^k\cdot A_j \subseteq A_i$;
        \item for all $e\in\idemp S$ and $i\in\{1,\dots,r\}$, $e\cdot  A_i \neq \emptyset$.
    \end{enumerate}
    Then the surjective homomorphism $\varphi\colon\operatorname{FIS}(x_1,\ldots, x_r)\to S$ induced by $\varphi(x_i)=s_i$ is idempotent-pure.\par
    Moreover, if $S$ is an inverse monoid, then the surjective homomorphism \\$\varphi\colon \FIM(x_1,\ldots,x_n)\to S$ induced by $\varphi(x_i)=s_i$ is idempotent-pure.
\end{prop}

\begin{proof}
    Let $\{x_1,\ldots,x_r\}$ be a set of cardinality~$r$ and let $\phi\colon \fis(x_1,\dots,x_r)\to S$
    be the unique semigroup homomorphism induced by the mapping of generators given by $\phi(x_i)=s_i$ for all $i\in\{1,\dots,r\}$.
    By the universal property of $\mathrm{FIS}(x_1,\ldots, x_r)$, $\phi$ is surjective. Let us assume for contradiction that $\phi$ is not idempotent-pure: that is, there exists
    a non-idempotent element $w\in\fis(x_1,\dots,x_r)$ such that $\phi(w)\in\idemp S$.
    By Theorem~\ref{thm:normalFormFIS}, $w$ can be written in the form $ex_{i_1}^{n_1}\cdots x_{i_k}^{n_k}$,
    where $e$ is an idempotent and $x_{i_1}^{n_1}\cdots x_{i_k}^{n_k}$ is a reduced word in the alphabet
    $\{x_1,\dots,x_r\}$. We shall distinguish two cases.\newline
    \textit{Case 1:}
    First assume that $i_1=i_k$. Let $j\in\{1,\dots,r\}$ be distinct from $i_1$. By property (3), $\varphi(w)\cdot A_j$ is non-empty, and so let $x$ be an element of this set. Furthermore, since $\phi(w)$ is an idempotent, we have that $\phi(w)\cdot A_j\subseteq A_j$, and hence $x\in A_j$.
	Moreover,
        \begin{align*}
            x \in \phi(w) \cdot A_{j} &= \phi(e) s_{i_1}^{n_1}\cdots s_{i_k}^{n_k} \cdot A_j\\
            &\subseteq\phi(e) s_{i_1}^{n_1}\cdots s_{i_{k-1}}^{n_{k-1}} \cdot A_{i_k}\\
            &\quad\vdots \\
            &\subseteq\phi(e)s_{i_1}^{n_{1}}\cdot A_{i_2}\\
            &\subseteq\phi(e)\cdot A_{i_1}\\
            &\subseteq A_{i_1},
        \end{align*}
        contradicting the hypothesis that $A_j$ and $A_{i_1 }$ are disjoint. \newline
    \textit{Case 2:} Now assume that $i_1\ne i_k$. Let $n\in\Z\setminus\{0,n_k\}$ and let $v = x_{i_1}^nw x_{i_1}^{-n}$.
	Using the fact that $\phi(w)$ is idempotent, it is straightforward to check that $\varphi(v)$ is also idempotent. Now, let $f=x_{i_1}^nex_{i_1}^{-n}$. The same reasoning gives us that $f\in \idemp S$.
	Moreover, $x_{i_1}^ne = (x_{i_1}^nex_{i_1}^{-n})x_{i_1}^n=fx_{i_1}^n$.

	It follows that $v = f x_{i_1}^{n_1+n}\cdots x_{i_k}^{n_k}x_{i_1}^{-n}$. Now, we are reduced to Case 1, and obtain a contraction with the statement that $\varphi(v)$ is idempotent.
    Hence, the assumption that $\phi(w)$ is idempotent is fallacious, proving that $\phi$ is idempotent-pure. \par
    Finally, if $S$ is a monoid, define $\phi\colon\FIM(x_1,\dots
    ,x_r)\to S$ such that for all $i\in\{1,\dots,r\}$, $\phi(x_i)=s_i$. The rest of the proof is identical to that in the inverse semigroup setting. 
\end{proof}

\begin{rem}
    If $S$ is an $r$-generated group, then Proposition~\ref{prop:pingPongLemma} reduces to the classic ping-pong lemma for groups, see for instance \cite[Lemma~3.19]{bridson1999metric} or the original construction of Fricke and Klein \cite{FrickeKlein}.
\end{rem}

Now we can state some corollaries of the ping-pong lemma for inverse monoids by applying Lemmas \ref{lem: idemp-pure homo} and \ref{lem:Meakin trees}.

\begin{cor} \label{cor:P semigroup}
	Let $S$ be an inverse monoid with generating set $ \{s_1, \cdots, s_{r}\}$ that satisfies the three conditions of Proposition~\ref{prop:pingPongLemma}. Then,
	\begin{enumerate}
        \item $S$ is $E$-unitary and $F$-inverse,
        \item the maximal group image of $S$ is the free group on $r$ generators, and 
        all $ \sigma(s_i)$ are distinct classes,
		\item all Schützenberger graphs of $S$ are trees.
	\end{enumerate}
\end{cor}
\begin{proof}
    By Lemma~\ref{lem:properties-of-fim}, the free inverse monoid on $r$ generators is $E$-unitary and $F$-inverse. Thus, Lemma~\ref{lem: idemp-pure homo} gives us that $S$ is also. 
    The third point of this same lemma gives us that the maximal group image of $S$ is isomorphic to that of $\FIM_r$. In particular, by \Cref{lem: free group},
    $S/ \sigma$ is isomorphic to $\F ( \sigma(s_1), \cdots, \sigma(s_{r}))$, and
    all the classes $\sigma(s_i)$ are distinct.
    
    A direct application of Lemma~\ref{lem:Meakin trees} gives that the \S graphs of $S$ are trees.
    \end{proof}

We now obtain a converse implication for Proposition~\ref{prop:pingPongLemma}.

\begin{prop}
	Let $S$ be an inverse monoid with generating set $ \{s_1, \cdots, s_{r}\}$ where $\sigma(s_{i})$ are distinct classes, and with maximal group image isomorphic to the free group
	$\F_{r}$. Then, there exists an action of $S$ on a set $Y$ and nonempty subsets $A_1,\dots,A_r\subseteq Y$ satisfying the following properties:
    \begin{enumerate}
        \item for all distinct $i,j\in\{1,\dots,r\}$, $A_i\not\subseteq A_j$;
        \item for all $k\in\Z\setminus\{0\}$ and distinct $i,j\in\{1,\dots,r\}$, $s_i^k\cdot A_j \subseteq A_i$;
        \item for every $e\in\idemp S$ and $i\in\{1,\dots,r\}$, $e\cdot A_i \subseteq A_i$.
    \end{enumerate}
\end{prop}

\begin{proof}
	Since $S \to S/ \sigma $ is a surjective homomorphism, $S/ \sigma$ is generated by the set $ \{ \sigma(s_1), \cdots \sigma(s_{r})\}$ (note that every generating set of $S/\sigma$ as a semigroup is a generating set of $S/\sigma$ as a group, in particular). Moreover, $S/ \sigma $ is isomorphic to $\F_{r }$ by assumption. Since finitely generated free groups are Hopfian and the elements $\sigma(s_i)$ are distinct, we have that $S/ \sigma$ is in fact isomorphic to $\F( \sigma(s_1), \cdots, \sigma(s_{r }))$.
	By composing $\sigma^{\natural }\colon S \to  S/\sigma$ with the left regular representation of the group $S/ \sigma \to \operatorname{Sym}(\F( \sigma(s_1), \cdots, \sigma(s_{r })))$, we define a
	global action $S \to \operatorname{Sym}(\F(\sigma(s_1), \cdots, \sigma(s_{r})))$ where $s \cdot g = \sigma(s)g$.
	For each $i \in \{1, \cdots, r\} $, define the subset $A_{i} \subseteq X$ to be all the group elements whose reduced word starts with the letter $\sigma(s_{i})$ or $\sigma(s_{i})^{-1}$. All the $A_{i}$ are therefore disjoint, and it is straightforward to check that they satisfy item~(2).
	For item (3), note that, for every $e\in\idemp S$, $\sigma(e) $ is the group identity, hence it fixes
	all elements of $S/\sigma $.
\end{proof}

To end this section, we collate the results we have obtained in the following proposition.
\begin{prop} \label{prop: P-P tfae}
	Let $r\in\N_{\ge2}$ and let $S$ be an inverse monoid with generating set $\{s_1,\dots,s_r\}$. The following are equivalent:
	\begin{itemize}
		\item $S$ satisfies the conditions of Proposition~\ref{prop:pingPongLemma}.
		\item The surjective homomorphism $\phi\colon \FIM(x_1, \dots, x_{r}) \to  S$ given by mapping generators $\phi(x_i)=  s_i$ is idempotent-pure.
			In particular, $S$ is $F$-inverse.
		\item Each $\sigma(s_{i})$ is a distinct class and $S/\sigma$ is isomorphic to the free group
	$\F_{r}$.
	\end{itemize}
\end{prop}

\section{Representations and free property of idempotent-pure quotients}
\label{sec:p-theorem}
In \Cref{sec:ping-pong}, we obtained a number of characterisations for inverse monoids that satisfy the conditions of the ping-pong lemma (\Cref{prop: P-P tfae}). In this section, we aim to better understand these semigroups in the following ways. First, we will give an explicit representation of these inverse monoids using McAlister's representation theorem (\Cref{ssec: Mcalister}).
Then, we will prove that these inverse monoids satisfy a freeness property (\Cref{cor: ping pong is free}) in a suitable subcategory of the category of inverse monoids; completing the analogy with the ping-pong lemma for groups, where the groups obtained are necessarily free.

\subsection{McAlister's P-Theorem}\label{ssec: Mcalister} We wish to give a characterisation of the inverse semigroups that arise from the ping-pong lemma (\Cref{prop:pingPongLemma}). For this, we will use \Cref{prop: P-P tfae},
in particular that the inverse monoids characterised by the ping-pong lemma are $E$-unitary with a free group as their maximal group image.
Let us recall the construction of the McAlister's representation theorem of $E$-unitary inverse semigroups.

\begin{defn}
    \label{def:mcAlisterTriple}
    A \emph{McAlister triple} $(G,\mathcal{X},Y)$ consists of a group $G$ acting on a partially ordered set $\mathcal{X}$, and $Y$ an order ideal of $\mathcal{X}$ which is a meet-semilattice such that: \begin{enumerate}
        \item $G\cdot Y=\mathcal{X}$
        \item For each $g\in G$, $g^{-1}\cdot Y\cap Y\ne \emptyset$.
    \end{enumerate}
    The \emph{P-semigroup} $\operatorname{P}(G,\mathcal{X},Y)$ associated with this triple consists of all pairs \\$(y,g)\in Y\times G$ such that $g^{-1}\cdot y\in Y$. Multiplication is given by $$(y,g)(y',g')\coloneqq(g(g^{-1}y\wedge y'), gg').$$ Inverses are given by $(y,g)^{-1}=(g^{-1}y,g^{-1})$.
    
\end{defn}
Note that the idempotents of $\operatorname{P}(G,\mathcal{X},Y)$ are precisely elements of the form $(y,1)$ for some $y\in Y$. Hence, the projection from $\operatorname{P}(G,\mathcal{X},Y)$ to $G$ given by $(y,g)\mapsto g$ is idempotent-pure, and so any P-semigroup is $E$-unitary. The McAlister representation theorem shows that the converse holds.

\begin{thm}[\cite{mcalister1974groups}]\label{thm: E-rep theorem}
	Let $S$ be an $E$-unitary inverse semigroup with maximal group image $G$. Then, there is a McAlister triple $(G,\mathcal{X},Y)$ such that \\$S \cong \operatorname{P}(G,\mathcal{X},Y)$.
\end{thm}

Although we do not reprove this theorem in full generality in this paper, we will detail a construction of this representation in the case that interests us, that is, for an $X$-generated $E$-unitary inverse
monoid $S$ whose maximal group image is $\F(X)$. The original ideas behind the construction that follows can be found in papers by Steinberg \cite{steinberg2003mcalister} and Szakács \cite{szakacs2024unitary}, both of which also contain a proof of the full representation theorem.

In the rest of this section, we consider $X$ to be a finite set (not to be confused with the posets $\mathcal{X}$ discussed previously) and $S$ to be an $X$-generated $E$-unitary inverse monoid with
maximal group image~$\F(X)$. By \Cref{prop: P-P tfae}, this is equivalent to the statement that the map $\FIM(X)\to S$ 
given by mapping generators to generators is idempotent-pure. The representation will be built using Munn trees in $\FIM(X)$, which we recall the definition of below. \par
Recall that, if $F$ is a finite-rank free group and $A\subseteq F$ is a free generating set (i.e. $\lvert A\rvert = \operatorname{rk} F$), then $\Cay(F,A)$ is a $2 \lvert A\rvert$-valent tree~\cite[Theorem 3.3.1]{loh2017geometric}.

\begin{defn}[Munn tree]
	Let $w$ be a non-empty word over $X\cup X^{-1}$. Then $w$ can be used to trace out a unique path in the Cayley graph of $\F(X)$, in the following way. Beginning at the identity, we follow the edges labelled by the successive letters of $w$, where inverses of letters of the form $x^{-1}$ are interpreted as traversing edges labelled $x$ backwards. The subtree of $\Cay(\F(X),X)$ that this traces out is known as the \emph{Munn tree} for $w$, denoted $\MT_w$. Together with the final vertex $g_w$ of $\MT_w$ that this path ends on, the pair $(\MT_w,g_w)$ is known as the \emph{Munn normal form} of~$w$.
\end{defn}

\begin{lem}[{\cite[Lemma 5.5.29]{LawsonBook}}]
    Let $w,w'$ be two words over $X\cup X^{-1}$.
    Then, $w$ and $w'$ represent the same element in $\FIM(X)$ if and only if $(\MT_w,g_w)=(\MT_{w'},g_{w'})$.
\end{lem}

We define the Munn tree $\MT_s$ of an element $s$ of $\FIM(X)$ as the Munn tree of any word representing it. Similarly, we define the \emph{Munn normal form} of an element of $\FIM(X)$ as the Munn normal form of any word over $X\cup X^{-1}$ representing it. As the above lemma shows, this normal form is well defined, and unique. The following theorem gives us the correspondence between the two normal forms we have seen so far, the Schein and Munn normal forms.
\begin{thm}[{\cite[Theorem 5.5.30]{LawsonBook}}]
    Let $s$ be an element of $\FIM(X)$ with Schein normal form $s=(a_1a_1^{-1})\cdots (a_na_n^{-1})a$. Note that since $a$ is a freely reduced word, we can treat it as a vertex of $\Cay(\F(X),X)$. Let $(\MT_s,g)$ be the Munn normal form of $s$. Then, $\MT_s=\bigcup_{i=1}^n\MT_{a_i}$, and $g=a$.
\end{thm}
\begin{rem}
    As a consequence of the above theorem, we can observe that the Munn normal form for any idempotent $u$ of $\FIM(X)$ is the pair $(\MT_u,1)$, since the root is empty. Moreover, since the choice of root -- equivalently the choice of distinguished vertex of $\MT_s$ -- does not affect the Munn tree itself, we observe that $\MT_s=\MT_{ss^{-1}}$ for any $s\in \FIM(X)$.
\end{rem}

Let us fix an idempotent-pure epimorphism $\phi\colon \FIM(X) \to S$. Now, we can associate a connected subtree $T_e$ of $\Cay(\F(X),X)$ to each idempotent $e$ of $S$ by setting $T_e:= \bigcup \{\MT_u: u\in \idemp{\FIM(X)}, \varphi(u)=e\}$.
\begin{lem}\label{lem: vertex of T}
	Let $g $ be the freely reduced word representing a vertex in $T_{e}$. Then, $e \preceq \phi(\mathbf{r}(g))$.
\end{lem}

\begin{proof}
	By construction of $T_{e}$, $g$ is the prefix of some $u \in \idemp{\FIM(X)}$ such that $\phi(u) = e$. In particular,
	$g $ is the prefix of some component $a_{1}$ of $u$.  Therefore, $u \preceq \mathbf{r}(a_1) \preceq \mathbf{r}(g) $.
\end{proof}

Now, let \[T\operatorname{E}(S):=\{T_e:e\in \operatorname{E}(S)\}.\] This set will play the role of the idempotents in the construction of the P-semigroup associated to $S$.

In the following lemma we prove that these graphs $T_{e}$ are in fact the \S graphs of $S$. This construction from Munn trees can be seen as a special case of Stephen's procedure \cite{stephen1990presentations} where the  \S graph of a word can be approximated from
its Munn tree.

\begin{prop}
    Let $e\in \operatorname{E}(S)$. Then $T_e$ and $S\Gamma(e)$ are isomorphic graphs.
\end{prop}
\begin{proof}
	By \Cref{lem: vertex of T}, if $g$ is a vertex of $T_e$, then it corresponds to a freely reduced word over $X$ and
	$e \preceq \phi(\mathbf{r}(g))$.
	Consider the map of graphs $f\colon T_e\to S\Gamma(e)$ given by $g\mapsto e \phi(g)$;
	this is well-defined on vertices since $\mathbf{r}(e \phi(g)) = e\phi(\mathbf{r}(g)) = e$.
        Clearly, this map preserves edges, so it remains to check that it is a bijection.
	To see that it is injective, suppose that $g,h$ are two reduced words over $X$, and that $f(g)=f(h)$. That is, we have $e \phi(g) = e \phi(h)$. Right-multiplying both sides by $\phi(h^{-1})$
    gives $e \phi(gh^{-1})=e \phi(\mathbf{r}(h)) = e$. 
    Hence, $e \phi(gh^{-1})$ is an idempotent of $S$ and, since $S$ is $E$-unitary, this implies that $\phi(gh^{-1})\in \operatorname{E}(S)$. Since $\phi $ is idempotent-pure, $gh^{-1} \in \idemp {\FIM (X)}$. Therefore, as $g $ and $h$ are freely reduced,
    this is only possible if $g=h$.

    We now turn to surjectivity of $f$. Vertices of $S\Gamma(e)$ are elements $s$ of $S$ such that $ss^{-1}=e$. Now, any element of $S$ is the image of some element of $\FIM(X)$ under~$\phi$, which have 
    Schein normal forms $ug$,
    $u\in \operatorname{E}(\FIM(X))$, $g$ a reduced word prefix of~$u$. Thus, $\phi(ug)=s$, and moreover since $\phi$ is idempotent-pure, we must have that $\phi(u)=ss^{-1}$.
    Hence, $g$ is a vertex of $T_{ss^{-1}}=T_e$, and $f(g)=s$.
\end{proof}

Define an action of $\F(X)$ on connected subtrees of $\Cay(\F(X),X)$ induced by left-multiplication at the vertices.
Let $\mathcal{T}:= \F(X)\cdot T\operatorname{E}(S)=\{g\cdot T_e: g\in \F(X), e\in \operatorname{E}(S)\}$. We obtain the following result for this action.

\begin{lem}\label{lem: rep action of trees}
    Let $e$ be an idempotent of $S$, $g\in \F(X)$ such that $g^{-1}$ is a vertex of $T_e$. Then, $g\cdot T_e=T_{\phi(g)e \phi(g^{-1})}$.
\end{lem}
\begin{proof}
    For lightness of notation, let $\bar{g}\coloneqq \phi(g)$.
    
    To prove forwards inclusion, let $v$ be a vertex of $g \cdot T_e$. Then, $v$ is represented by the freely reduced word of $gh$, for some reduced word $h \in F(X)$ which 
    is a prefix of some idempotent $u\in \operatorname{E}(\FIM(X))$ such that $\phi(u)=e$. Since, $h $ is a prefix of $u$ then, as words, $gh$ is a prefix of $gu$, and by construction
	$ v \in \MT_{ \mathbf{r}(gu)}$ with $\phi( \mathbf{r}(gu)) = \bar{g} e \bar{g}^{-1}$. Therefore, $ v \in T_{ \bar{g} e \bar{g}^{-1}}$.

    Turning to reverse inclusion, let $v$ be a vertex of $T_{\bar{g}e \bar{g}^{-1}}$. We showed in the previous point that $$g^{-1}\cdot v\in T_{\bar{g}^{-1}(\bar{g}e\bar{g}^{-1})\bar{g}}=T_{\phi(gg^{-1})e\phi(gg^{-1})}.$$
    Since $g^{-1}$ is a vertex of $T_e$, by \Cref{lem: vertex of T}, $e \preceq  \phi( \mathbf{r}(g^{-1})) $ and
    \[
	    T_{\phi(gg^{-1})e\phi(gg^{-1})} = T_{e}.
    \]
    Thus, we have that $u\coloneqq g^{-1}\cdot v$ is a vertex of $T_e$ and, since $v = g\cdot g^{-1}\cdot v= g\cdot u$, then $v\in g\cdot T_e$.
\end{proof}

In \cite{steinberg2003mcalister} a version of McAlister's theorem is shown using the \S graphs as $Y$ in the triple. In \cite{szakacs2024unitary}, the representation is used using \emph{closure operators} on subgraphs of $\Cay(G)$, where $G$ is the maximal group image. In our case, $G=\F(X)$, and the closure of a subgraph is the smallest $T_e$ that contains it, and so these approaches are equivalent. We now prove the special case for when $S$ is an $X$-generated $E$-unitary inverse semigroup with maximal group image~$\F(X)$, in particular the proofs make use of all \S graphs being trees.

\begin{lem}
    Let $\F(X)$ act on $\mathcal{T}$ by $g\cdot hT_e:=ghT_e$. Then $(\F(X),\mathcal{T},T\operatorname{E}(S))$ is a McAlister triple.
\end{lem}
\begin{proof}
    $\mathcal{T}$ is a poset with the ordering of reverse inclusion: $A\prec B$ if  $A\supset B$. As for $T\operatorname{E}(S)$, this is precisely the order ideal of $\mathcal{T}$ generated by $T_{1_S}$ (recall that $1_S\in \operatorname{E}(S)$). Indeed, for any $u,v\in  \operatorname{E}(\FIM(X))$, $u\preceq v $ implies $ \MT_u\supseteq \MT_v$. Since $\phi\colon \FIM(X)\to S$ is order preserving on the idempotents, we have that for any $e,f\in \operatorname{E}(S)$, $e\preceq f$ implies that $ T_f\supseteq T_e$. In particular, for any $e\in \operatorname{E}(S)$, $e\preceq 1_S$, and thus $T_e\supseteq T_{1_S}$. 

    Moreover, $T\operatorname{E}(S)$ together with the meet operation of union is a meet-semilattice. Again, we start by checking this at the level of $\FIM_n$: let $u,v\in \operatorname{E}(\FIM(X))$, we have that $\MT_{u\wedge v}=\MT_u\cup \MT_v$ \cite[Proposition 6.4.3]{LawsonBook}.     Now, if $e,f\in \operatorname{E}(S)$, we have: \begin{align*}
        T_{e\wedge f}&= \bigcup \{\MT_{u}:u\in \operatorname{E}(\FIM(X)), \phi(u)=e\wedge f\}\\&= \bigcup \{\MT_u: u=u_1\wedge v_1, \phi(u_1)=e, \phi(v_1)=f\}\\&=\bigcup \{\MT_{u_1\wedge v_1}:\phi(u_1)=e, \phi(v_1)=f\}\\&=\bigcup \{\MT_{u_1}\cup \MT_{v_1}: \phi(u_1)=e, \phi(v_1)=f\}\\&= T_e\cup T_f.
    \end{align*}
    
For the final two criteria of Definition~\ref{def:mcAlisterTriple}, note that $\F(X)\cdot T\operatorname{E}(S)=\mathcal{T}$ by definition. Moreover, we want to show that for any $g\in \F(X)$, we have that\\$g^{-1}\cdot T\operatorname{E}(S)\cap T\operatorname{E}(S)\ne \emptyset$. We consider $g$ to be a reduced word over $X$, and again let $\bar{g}=\varphi(g)$. Note that $g$ is a vertex of $T_{\bar{g}\bar{g}^{-1}}\in T\operatorname{E}(S)$. Then, by \Cref{lem: rep action of trees}, $g^{-1}\cdot T_{\bar{g}\bar{g}^{-1}}=T_{\bar{g}^{-1}\bar{g}\bar{g}^{-1}\bar{g}}=T_{\bar{g}^{-1}\bar{g}}\in T\operatorname{E}(S)$. This concludes the proof.
\end{proof}
\begin{rem}\label{rem: E-phi dependance]}
    Note that the construction of the McAlister triple $(\F(X),X,T\operatorname{E}(S))$ depends on exactly three things: the generating set $X$; the set $T\operatorname{E}(S)$, which itself is completely determined by the meet-semilattice structure of $\operatorname{E}(S)$; \emph{and} the map $\phi|_{\operatorname{E}(\FIM(X))}\colon\operatorname{E}(\FIM(X))\to \operatorname{E}(S)$.
\end{rem}
\begin{defn}\label{def: P semigroup}
    Let $P_{X,\operatorname{E}(S),\phi}$ be the P-semigroup associated with the McAlister triple $(\F(X),\mathcal{T},T\operatorname{E}(S))$.
\end{defn}

\begin{prop}\label{prop: rep thm P(Fn)}
    Let $S$ be an $X$-generated inverse monoid such that the canonical surjective homomorphism $\phi\colon\FIM(X)\to S$ is idempotent-pure. Then \\ $S\cong P_{X,\operatorname{E}(S),\phi}$.
\end{prop}
\begin{proof}
    Let $\Phi\colon P_{X,\operatorname{E},\varphi}\to S$ be the map given by $(T_e,g)\mapsto eg$. We shall break the proof that $\Phi$ is a semigroup isomorphism into smaller claims.
    
    \begin{claim}
        $\Phi$ is a semigroup homomorphism.
    \end{claim}

    \begin{claimproof}
        Let $(T_e,g)$ and $(T_f,h)$ be two elements of $P_{X,\operatorname{E}(S),\phi}$. Then \begin{align*}
        (T_e,g)\cdot (T_f,h)&= (g\cdot(g^{-1}\cdot T_e\wedge T_f),gh)\\&= (g\cdot T_{g^{-1}egf},gh)\\&=(T_{gg^{-1}egfg^{-1}}, gh).
    \end{align*}
    Hence, $\Phi((T_e,g)\cdot (T_f,h))=gg^{-1}egfg^{-1}gh$. Since $gg^{-1}$ is an idempotent, idempotents commute, and $gg^{-1}\prec e$, we have that \begin{align*}
    gg^{-1}egfg^{-1}gh&=gg^{-1}eg(g^{-1}g)fh\\&=gg^{-1}egfh\\&=eg\cdot fh,
\end{align*}
    and so $\Phi((T_e,g)\cdot (T_f,h))=\Phi(T_e,g)\cdot \Phi(T_f,h)$.
    \end{claimproof}
    
    \begin{claim}
        $\Phi$ is injective.
    \end{claim}

    \begin{claimproof}
        Suppose $\Phi(T_e,g)=\Phi(T_f,h)$, that is, $eg=fh$. Then there exist idempotents $u,v\in \operatorname{E}(\FIM(X))$ such that $\phi(ug)=eg=fh=\phi(vh)$. Since $\phi$ is idempotent-pure, we must have that $\varphi(u)=\varphi(f)$ and $g=h$, and so $T_e=T_f$ and $g=h$.
    \end{claimproof}

    \begin{claim}
        $\Phi$ is surjective.
    \end{claim}

    \begin{claimproof}
        We have that $\phi:\FIM(X)\to S$ is surjective and factors through the maps $\psi\colon\FIM(X)\to P_{X,\operatorname{E}(S), \phi}$ and $\Phi\colon P_{X,\operatorname{E}(S),\phi}\to S$ given by $\psi(ug)=(T_{\phi(u)},g)$. Since $\phi$ is surjective, $\Phi$ must be as well.
    \end{claimproof}

    This concludes the proof of the proposition, showing that $\Phi\colon P_{X,\operatorname{E},\varphi}\to S$ is an isomorphism.
\end{proof}
\subsection{Free property of idempotent-pure quotients}

We have now obtained a complete characterisation of the $X$-generated inverse monoids that satisfy the requirements of the ping-pong lemma as P-semigroups. While it may seem surprising that these inverse monoids are not themselves free, in the sense that they are isomorphic to $\FIM(X)$, what we have is in fact the idempotent structure-relative version of this notion. To clarify this, we prove that an inverse monoid satisfying any of the conditions of Proposition~\ref{prop: P-P tfae} is indeed the free object in a smaller category that depends on its specific idempotent structure (Corollary~\ref{cor: ping pong is free}).

\begin{defn}
    Let $\phi\colon\operatorname{E}(\FIM(X))\to E$ be a surjective meet-preserving map onto a meet semilattice $E$. Let $\sim$ be the congruence of $\FIM(X)$ generated by $\ker(\phi)$. Now, define $P_{X,E,\phi}$ as the quotient $\FIM(X)/{\sim}$. We denote elements of this semigroup as equivalence classes of elements in $\FIM(X)$ in Schein normal form: $[ug]_{\sim}\in P_{X,E,\phi}$, where $u$ is idempotent and $g$ is a reduced word with $u\preceq \mathbf{r}(g)$.
\end{defn}
\begin{lem}\label{lem: quotients are id-pure}
    The quotient map $\phi^\star\colon\FIM(X)\to P_{X,E,\phi}$ is idempotent-pure. Thus, $P_{X,E,\phi}\cong P_{X,\operatorname{E}{(P_{X,E,\phi})},\phi^\star}$, where the latter is the P-semigroup from \Cref{def: P semigroup}, via the isomorphism $[ug]_{\sim}\mapsto (T_{\phi(u)},g)$. Moreover, $\operatorname{E}(P_{X,E,\phi})$ and $E$ are isomorphic as meet-semilattices.
\end{lem}
\begin{proof}
    The first statement is an immediate consequence of ~\Cref{lem:Meakin trees}, $(2)\implies (1)$. Then, the second statement is a consequence of \Cref{prop: rep thm P(Fn)}. Finally, the meet-semilattices are isomorphic since $\phi^\star|_{\operatorname{E(\FIM(X))}}=\phi$ by \Cref{lem:Meakin trees}, $(2)\implies (1)$.
\end{proof}
From now on, we no longer distinguish between the monoids $P_{X,E,\phi}$ and the monoids $P_{X,\operatorname{E}(P_{X,E,\phi}),\phi^\star}$, hence the concurrence of notation. As such, we consider elements of $P_{X,E,\phi}$ to be of the form $(T_{\phi(u)},g)$ for some $u\in \operatorname{E}(\FIM(X))$, $g\in \F(X)$ with $u \preceq gg^{-1}$.
\begin{rem}
    Note that given an $X$-generated inverse monoid $S$ that satisfies the conditions of the ping-pong lemma for inverse monoids (Proposition~\ref{prop:pingPongLemma}), the representation theorem (Theorem~\ref{prop: rep thm P(Fn)}) gives us that $S$ is isomorphic to $P_{X,\operatorname{E}(S),\phi}$ where $\phi\colon\FIM(X)\to S$ is the idempotent-pure epimorphism mapping generators to generators. Conversely, given some $P_{X,E,\phi}$ as defined above, the second point of \Cref{lem: quotients are id-pure} and Proposition~\ref{prop: P-P tfae} show that this monoid satisfies the conditions of the ping-pong lemma for inverse semigroups. Thus, we have a one-to-one correspondence between the two sets: 
    \[
    \begin{Bmatrix}
        \text{$E$-unitary inverse}\\ \text{monoids with}\\\text{maximal group}\\\text{image $\F(X)$}
    \end{Bmatrix}\leftrightarrow 
    \begin{Bmatrix}
        \text{meet-preserving}\\\text{congruences on}\\\operatorname{E}(\FIM(X))
    \end{Bmatrix}.
    \]
\end{rem}
We now turn to defining the suitable subcategories of which these monoids will be the free objects.
\begin{defn} \label{def: lower idemp str}
    Let $E$ and $F$ be two meet-semilattices that admit surjective meet-preserving maps $\phi\colon \operatorname{E}(\FIM(X))\to E$ and $\psi\colon \operatorname{E}(\FIM(X))\to F$. We say that $(F,\psi)$ has \textit{lower idempotent structure} than $(E,\phi)$ if there exists a surjective meet-preserving map $\theta\colon E\to F$ that makes the following diagram commute:
    \[ \begin{tikzcd}
        \operatorname{E}(\FIM(X)) \ar[r, "\psi"] \ar[d, "\phi"'] & F  \\
        E \ar[ru, "\theta"'] & 
    \end{tikzcd}\]
    We denote this as $(F,\psi)\prec (E,\phi)$. Let $S$ be an inverse monoid with the property that for any homomorphism $\psi\colon\FIM(X)\to S$, the pair $(\operatorname{E}(S),\psi|_{\operatorname{E}(\FIM(X))})$ has lower idempotent structure than $ (E,\phi)$. We say that $\operatorname{E}(S)$ has lower idempotent structure than $(E,\phi)$, which we denote by $\operatorname{E}(S)\prec (E,\phi)$.
\end{defn}

\begin{defn}
    Let $E$ be a meet-semilattice with a surjective meet-preserving map $\phi\colon\operatorname{E}(\FIM(X))\to E$. Let $\mathcal{C}_{X,E,\phi}$ denote the category whose objects are inverse monoids $S$ such that $\operatorname{E}(S)\prec(E,\phi)$, and whose morphisms are inverse monoid homomorphisms. 
\end{defn}
\begin{prop}\label{prop: univ. property}
    
    The monoid $P_{X,E,\phi}$ is the free object in the category $\mathcal{C}_{X,E,\phi}$ for the inclusion of its generating set $i:X\hookrightarrow P_{X,E,\phi}$. That is, for any $S\in \mathcal{C}_{X,E,\phi}$ and for any map of sets $f\colon X\to S$ there is a unique homomorphism $f^\star\colon P_{X,E,\phi}\to S$ such that $f^{\star}\circ i=f$.
\end{prop}
\begin{proof}
    The epimorphism $\phi^\star\colon\FIM(X)\to P_{X,E,\phi}$ given by mapping generators to generators is such that $\phi^\star|_{\operatorname{E}(\FIM(X))}=\phi$. Let $j\colon X\hookrightarrow \FIM(X)$ be the inclusion map of the generators of $\FIM(X)$, chosen so that $\phi^\star\circ j=i$. As $\FIM(X)$ is the free object for the set $X$ in the category of inverse monoids, there is a unique homomorphism $\psi^\star\colon\FIM(X)\to S$ such that $\psi^\star\circ j=f$. Let $\psi=\psi^\star|_{\operatorname{E}(\FIM(X))}$.  Recall that every element $s$ of $\FIM(X)$ can be written uniquely in Schein normal form $s=ug$, where $u\in \operatorname{E}(\FIM(X))$ and $g\in F(X)$, with $g$ a vertex of $\MT(u)$.

    Now, since $S\in \mathcal{C}_{X,E,\phi}$, we have that $(\operatorname{E}(S),\psi)\prec (E,\phi)$, and so there exists a surjection $\theta\colon E\to \operatorname{E}(S)$ satisfying the diagram from Definition~\ref{def: lower idemp str}. We extend this map to a homomorphism $\theta^\star\colon P_{X,E,\phi}\to S$ as follows. For $(T_{\phi(u)},g)\in P_{X,E,\phi}$, let $\theta^{\star}(T_{\phi(u)},g)):=\psi^\star(ug)$. The rest of the proof consists of checking that this map is the sought after unique homomorphism.
    
    \begin{claim}
        $\theta^\star$ is well defined.
    \end{claim}
    
    \begin{claimproof}
        Let $u,v\in [u]_\sim$. By definition, $\phi(u)=\phi(v)$, and thus $\theta(\phi(u))=\theta(\phi(v))$. We have that $\theta\circ \phi=\psi$, and so $\psi(u)=\psi(v)$. Now, for $u,v\in [u]_\sim$, \\$$\theta^\star((T_{\phi(u)},g))=\psi(ug)=\psi(u)\psi(g)=\psi(v)\psi(g)=\psi(vg)=\theta^\star((T_{\phi(v)},g)).\qedhere$$
    \end{claimproof}

    \begin{claim}
        $\theta^\star$ is a homomorphism.
    \end{claim} 
    
    \begin{claimproof}
        Let $(T_{\phi(u)},g), (T_{\phi(v)},h)\in P_{X,E,\phi}$. Both $\phi^\star$ and $\psi^\star$ are homomorphisms. Thus, \begin{align*}
        \theta^\star((T_{\phi(u)},g)\cdot(T_{\phi(v)},h)^{-1})&=\theta^\star(\phi^\star(ug)\phi^\star(vh)^{-1})\\&=\theta^\star(\phi^\star(ug(vh)^{-1}))\\&=\psi^\star(ug(vh)^{-1})\\&= \psi^\star(ug)\psi^\star(vh)^{-1}\\&= \theta^\star((T_{\phi(u)},g))\cdot \theta^\star((T_{\phi(v)},h))^{-1}.\qedhere
    \end{align*}
    \end{claimproof}

    Lastly, recall that we have that $\phi^\star\circ j=i$. Thus, $\theta^\star\circ i=\theta^\star\circ \phi^\star\circ j=\psi^\star\circ j=f$. 
    Now, since $\theta^\star$ is determined on the generators, it is unique.
    We conclude that setting $f^\star=\theta^\star$ gives the required unique homomorphism.
\end{proof}
\begin{cor}\label{cor: ping pong is free}
    Let $S$ be an $X$-generated inverse monoid satisfying any of the equivalent conditions of \Cref{prop: P-P tfae}. Then $S$ is the free object over $X$ in the category $\mathcal{C}_{X,\operatorname{E}(S),\phi|_{\operatorname{E(\FIM(X))}}}$.
\end{cor}
\begin{proof}
    By Corollary~\ref{cor:P semigroup}, $S$ is $E$-unitary with maximal group image $\F(X)$, and hence by the representation theorem (Theorem~\ref{prop: rep thm P(Fn)}), $S$ is isomorphic to $P_{X,\operatorname{E}(S),\phi|_{\operatorname{E}(\FIM(X))}}$. The latter is the free object of $X$ over $\mathcal{C}_{X,\operatorname{E}(S),\phi|_{\operatorname{E(\FIM(X))}}}$ by Proposition~\ref{prop: univ. property}.
\end{proof}
\section{Application to hyperbolic inverse monoids}
\label{sec:hyp-inv-monoids}
In this section we give an application of Proposition~\ref{prop:pingPongLemma} -- a Tits alternative for $E$-unitary hyperbolic inverse monoids. We begin by defining this class of monoids.
\begin{lem}[{\cite[Proposition 5.2.4]{magan2021amenability}}]
    \label{lem:quaIsoSchGra}
    Let $S$ be an inverse monoid with finite generating sets $X$ and $X'$. Then the \S graph of $e$ relative to $X$ and the \S graph of $e$ relative to $X'$ are quasi-isometric.
\end{lem}

Because hyperbolicity is a quasi-isometry invariant notion~\cite[Proposition 7.2.9]{loh2017geometric}, in view of Lemma~\ref{lem:quaIsoSchGra}, we obtain a sensible notion of hyperbolic inverse monoids~\cite[Section 5]{Gray2019AlgorithmicPO}:
\begin{defn}
\label{defn:hyp-inverse-monoid}
    A finitely generated inverse monoid $S$ is called \textit{hyperbolic} if for some, and therefore any, generating set $X$ there exists some $\delta\geq0$ such that the Sch\"{u}tzenberger graphs of $S$ with respect to $X$ are all $\delta$-hyperbolic.
\end{defn}
The proof of the following lemma was given in private communication with N\'ora Szak\'acs. It is set to appear in upcoming work by Szak\'acs and Aakre.
\begin{lem}
\label{lem:hyp-max-grp-img}
    If $S$ is a hyperbolic inverse monoid, then the Cayley graph of the maximal group image of $S$ is $\delta$-hyperbolic.
\end{lem}

\begin{cor} \label{cor:Ghyp}
    If $S$ is a hyperbolic inverse monoid, then its maximal group image is hyperbolic.
\end{cor}
\begin{proof}
    Let $G$ be the maximal group image of $S$. The group $G$ is then generated by the $\sigma$-classes of the generators of $S$, and so it is finitely generated. By \Cref{lem:hyp-max-grp-img} its Cayley graph is hyperbolic. Therefore $G$ is hyperbolic.
\end{proof}

In Definition~\ref{defn:hyp-inverse-monoid}, hyperbolicity is defined on a monoid \(S\) using a uniform hyperbolicity constant \(\delta \ge 0\) on all Sch\"{u}tzenberger graphs of \(S\). We give the example below to illustrate why a uniform constant is necessary. In particular, we show that if the assumption of uniform hyperbolicity is removed, then Corollary~\ref{cor:Ghyp} fails.
\begin{ex}   
    Consider \(S = \FIM(\alpha) \times \FIM(\beta)\). We claim that all the Sch\"{u}tzenberger graphs are hyperbolic, yet the Cayley graph of the maximal group image of \(S\) is isometric to \(\mathbb{Z}^2\). The main point is in showing that the Sch\"{u}tzenberger graphs of \(S\) are hyperbolic.
This is true by the following fact. Recall from the definition of \S graphs, that for \(s,t \in S\), we have \( \mathbf{r}(s) = \mathbf{r}(t)\) if and only if \(s\)
and \(t\) are vertices of the same Sch\"{u}tzenberger graph. Moreover, \( \mathbf{r}(s) = \mathbf{r}(t)\) if and only if \(s\) and \(t\) generate the same right ideal, \(sS = tS\) \cite[Section~3.2, Proposition~2(2)]{LawsonBook}. As ideals of a product are products of ideals, Sch\"{u}tzenberger graphs of \(S\) are exactly the direct products of these Sch\"{u}tzenberger graphs in \(\FIM(\alpha)\) and \(\FIM(\beta)\).
Hence, all Sch\"{u}tzenberger graphs of \(S\) correspond to finite subsets of \(\mathbb{Z}^2\), which are hyperbolic. However, the maximal group image of \(S\) is the maximal group image of each of the factors, which is \(\mathbb{Z} \times \mathbb{Z} \cong \mathbb{Z}^2\) and thus not hyperbolic.
\end{ex}

\subsection{A Tits alternative for $E$-unitary inverse monoids}

In the case of groups, one of the classical applications of the ping-pong lemma is to prove a Tits alternative for hyperbolic groups. The statement in this case reads as follows.
\begin{thm}[{\cite[III, Proposition 3.20]{bridson1999metric}}]  \label{thm: mini-tits group}
    Let $G$ be a hyperbolic group, and let $g,h\in G$ be two elements of infinite order. Then either: \begin{enumerate}
	    \item the subgroup $\langle g,h\rangle_G$ is virtually $\mathbb{Z}$, or
        \item there are $m,n\in \mathbb{N}$ such that $\langle g^n,h^m\rangle_G$ a non-abelian free group of rank~$2$, freely generated by $\{g^n,h^m\}$.
    \end{enumerate}
\end{thm}
If elements $g$ and $h$ satisfy $(2)$, they are called \emph{independent}.

The ping-pong lemma for groups is an important ingredient for the proof of the second item. In particular the following lemma is used.
\begin{lem} \label{lem AB}
    Let $g$ and $h$ be independent infinite order elements of a hyperbolic group $G$ with generating set $S$. Then there exist $n,m\in \mathbb{Z}\setminus\{0\}$ and disjoint sets $A,B\subset\Cay(G,S)$ such that $g^{k\cdot n}\cdot A\subseteq B$ and $h^{k\cdot m}\cdot B\subseteq A$ for all $k\in \mathbb{Z}\setminus\{0\}$.
\end{lem}

As an application of \Cref{prop:pingPongLemma}, we obtain the following analogue of the Tits alternative for $E$-unitary inverse monoids.

\begin{thm}\label{thm: mini-tits isg}
    Let $S$ be an $E$-unitary hyperbolic inverse monoid. Let $s$ and $t$ be two elements of $S$ such that for any $k\in\mathbb{Z}\setminus\{0\}$, we have $s^k,t^k\notin \operatorname{E}(S)$. Then either: \begin{enumerate}
        \item the maximal group image of $\langle s,t\rangle_S$ is virtually $\mathbb{Z}$, or
	\item there exist $m,n\in \mathbb{N}$ such that the surjective homomorphism
        \[\phi:\FIM(a,b) \to \langle s^n,t^m\rangle_S\]
	defined by $\phi(a) = s^{n}$ and $\phi^{m}(b) = t^{n}$ is idempotent-pure.
    \end{enumerate}
\end{thm}

In order to prove this, we need the following lemma:

\begin{lem}\label{lem: max subgroup}
    Let $S$ be an $E$-unitary inverse monoid, and let $T\leq S$ be a inverse submonoid. Let $\sigma^{\natural}\colon S\to G$ and $\tau^\natural\colon T\to H$
    be the surjective homomorphisms onto the group images of $S$ and $T$ respectively. Then, we have $$H\cong  \sigma^\natural(T) \leq G.$$
\end{lem}
\begin{proof}
    Let $\phi\colon H\to  \sigma^\natural(T)$ be the surjective homomorphism given by $\phi(\tau^\natural(t))\coloneqq \sigma^\natural(t)$. This map is well-defined by maximality of $H$ with respect to $T$.
    We prove that $\phi$ is injective. Let $t_1,t_2\in T$ be such that $\sigma^\natural(t_1)=\sigma^\natural(t_2)$. Then they are in the same $\sigma$-class of $S$, and hence there exists some $e\in \operatorname{E}(S)$ such that $et_1=et_2$. It follows that $et_1(et_2)^{-1}$ is an idempotent. We have that \begin{align*}
        et_1(et_2)^{-1}&= et_1t_2^{-1}e \\ &=ee't_1t_2^{-1} \text{ for some }e'\in \operatorname{E}(S) \\& =ft_1t_2^{-1} \ \ \text{ for some } f\in \operatorname{E}(S)
    \end{align*}
    and hence $ft_1t_2^{-1}\in \operatorname{E}(S)$. Now, by $E$-unitarity of $S$, $t_1t_2^{-1}\in \operatorname{E}(S)$. In particular, since $t_1t_2^{-1}\in T$, we have that $t_1t_2^{-1}\in \idemp T$. Thus, $\tau^\natural(t_1)=\tau^\natural(t_2)$. This concludes the proof that $\phi$ is injective, and in particular, is an isomorphism.
\end{proof}

\begin{proof}[Proof of Theorem~\ref{thm: mini-tits isg}]

Let $S$ be an $E$-unitary hyperbolic inverse monoid with finite generating set $X$. Let $s$ and $t$ be two elements of $S$ as in the statement of the theorem and let $\sigma^\natural \colon S\to G$
be the canonical surjective homomorphism from $S$ onto its maximal group image. Since $s^k\notin \operatorname{E}(S)$ for all $k\in \mathbb{Z}\setminus\{0\}$ and by $E$-unitarity of $S$, we have that $\sigma^\natural(s^k)\ne 1$ for all $k\in \mathbb{Z}\setminus\{0\}$. The same holds for $t$, and hence $\sigma^\natural(s)$ and $\sigma^\natural(t)$ have infinite order in $G$. 

Suppose first that $\sigma^\natural(s)$ and $\sigma^\natural(t)$ are not independent in $G$. By Corollary~\ref{cor:Ghyp}, $G$ is hyperbolic. Then, by the Tits alternative for groups (Theorem~\ref{thm: mini-tits group}), the subgroup $\langle \sigma^\natural(s),\sigma^\natural(t)\rangle_G$ is virtually $\mathbb{Z}$. By Lemma~\ref{lem: max subgroup}, this implies that the maximal group image of the inverse submonoid of $S$ generated by $\{s,t\}$ has maximal group image $H$ virtually isomorphic to $\mathbb{Z}$. 
for some McAlister triple $(H,\mathcal{X},Y)$ with $H$ virtually $\mathbb{Z}$. 
This concludes the first half of the alternative.

Now, suppose that $\sigma^\natural(s)$ and $\sigma^\natural(t)$ are independent. Consider the action of $S$ on $\Cay(G,X)$ induced by the action on the vertices given by $s\cdot g:=\sigma^\natural(s)g$. Note that idempotents act trivially. Thus, applying Lemma~\ref{lem AB}, there exist $n,m\in \mathbb{Z}\setminus\{0\}$ and disjoint sets $A,B\subset \Cay(G,X)$ such that $s^{n\cdot k}\cdot A\subseteq B$ and $t^{m\cdot k}\cdot B\subseteq A$ for all $k\in \mathbb{Z}\setminus\{0\}$. Thus, $A$ and $B$ satisfy the conditions of Proposition~\ref{prop:pingPongLemma}, and we conclude that $\phi$ is an idempotent-pure surjective isomorphism.
\end{proof}

\begin{rem}
    It should be noted that in the above proof, the use of Lemma~\ref{prop:pingPongLemma} was not strictly necessary. By Lemma~\ref{lem: max subgroup}, it suffices to show that the subgroup generated by $\langle \sigma^\natural(s)^n,\sigma^\natural(t)^m\rangle_G$ is free for large enough $n,m$, which can be done using the Tits alternative for hyperbolic groups. However, we have shown that Lemma~\ref{prop:pingPongLemma} can be applied to prove Tits alternative type results. We expect that a similar version of the Tits alternative also holds for non $E$-unitary hyperbolic inverse monoids, in which case the geometry of the maximal group image is less helpful in understanding the structure of the monoid. In such a setting, the use of a ping-pong lemma for inverse monoids proper would be required. Currently, the literature does not provide a solid enough basis to attempt to emulate the general proof for the Tits alternative for hyperbolic groups. For instance, it is not clear that the orbits of infinite-order elements are quasi-convex in the \S graphs of a hyperbolic inverse monoid. It seems that a geometric understanding of commutators in inverse monoids would be an important step towards this objective.
\end{rem}

\section{Application to the Cuntz inverse monoid}
\label{sec:Cuntz}
In this section we give an example of a non $E$-unitary inverse monoid which contains $\operatorname{P}(F_k,X,Y)$ inverse submonoids. The Cuntz Inverse monoid can be thought of as the `monoid version' of Thompson's group $V$, which is known to contain the free group of rank $k$ for every $k$~\cite{BleakSalazarDiaz}.

\subsection{The Cuntz Inverse Monoid}
We use the notation and definitions from \cite{LawsonAF}.

The \emph{polycyclic monoid $P_n$} (from which we will construct the Cuntz inverse monoid) is defined by the presentation
\[P_n=\text{Inv}\langle a_0,...,a_{n-1},a_0^{-1},...,a_{n-1}^{-1} \mid a_i^{-1}a_i=1 \text{ and }a_i^{-1}a_j = 0 ,i\neq j\rangle.\]

The polycyclic monoid is an inverse monoid with zero. It acts by partial bijections on the set $A_n^{\omega}$ of infinite words over the alphabet $A_n=\{0,...,n-1\}$, where the element $a_i$ prepends the letter $i$, and $a_i^{-1}$ removes letter $i$ from the beginning of a word (where possible). Let $A_n^*$ denote the set of finite words over $A_n$. Every non-zero element of $P_n$ can be written in the form $yx^{-1}$ where $x,y\in A_n^*$. The element $yx^{-1}$ removes $x$ as a prefix of an infinite word and replaces it with $y$.

The \emph{Cuntz inverse monoid $C_n$} is constructed form $P_n$ by certain sums of elements. A set $\{x_1,...,x_r\}$ is called a \emph{prefix code} if $x_i\in A_n^*$ for all $i$ and the $x_i$ are pairwise prefix incomparable. An element of $C_n$ is denoted by
\[\begin{pmatrix}
    x_1 &... & x_r\\
    y_1 & ... & y_r
\end{pmatrix}\]
where $\{x_1,...,x_r\}$ and $\{y_1,...,y_r\}$ are prefix codes. It acts partially on $A_n^\omega$ by
\[x_iw\mapsto y_iw,\;\;\;w\in A_n^\omega.\]

The group of units of $C_n$ is the Higman-Thompson group $V_n$. Note also that $C_n$ is not $E$-unitary, as it has a zero.

\subsection{The Submonoid}
The ping-pong lemma (Proposition~\ref{prop:pingPongLemma}) can be used to find inverse submonoids of the form
$\operatorname{P}(F_2,X,Y)$ (see Section~\ref{sec:p-theorem}) of $C_n$. We will now illustrate an example of this.

Let $s,t\in C_2$ be the elements
\[s=\begin{pmatrix}
    0 & 111 & 100 & 110 \\
    1000&0&1001&11
\end{pmatrix}\]
\[t=\begin{pmatrix}
    1 & 000 & 011 & 001\\
    0111 &1 &0110 &00 
\end{pmatrix}.\]
For the rest of this section, we will identify $\mathbf{d}(a)$ with the domain of the action of $a \in C_2$, that is the subset
$ \mathbf{d}(a) \cdot  A_2^{\omega}$. Similarly, we identify $ \mathbf{r}(a)$ with the subset $\mathbf{r}(a) \cdot A_2^{\omega} =
a \cdot A_2^{\omega}$.

We will need the following lemma.
\begin{lem}\label{lem:ranges}
    Let $a$ be a word in $\{s,t,s^{-1},t^{-1}\}$ and suppose that 
    \[1A_2^{\omega}\subseteq \textbf{r}(a).\]
    Then,
    \[0A_2^\omega\subseteq\textbf{r}(s^na)\]
    for all $n\in \mathbb{Z}\setminus\{0\}$. Furthermore, for all $n\in \mathbb{Z}\setminus\{0\}$ there exists a subset $U\subseteq 1A_2^\omega$ such that 
    \[U\subseteq\textbf{r}(s^na).\]
\end{lem}
\begin{proof}
    For $w\in A_2^\omega$ we have 
    \[\ldots\overset{s}{\mapsto}11001w\overset{s}{\mapsto}1101w\overset{s}{\mapsto}111w\overset{s}{\mapsto}0w\]
    and 
    \[\ldots\overset{s^{-1}}{\mapsto}100110w\overset{s^{-1}}{\mapsto}10010w\overset{s^{-1}}{\mapsto}1000w\overset{s^{-1}}{\mapsto}0w.\]
    Therefore every word of the form $0w$ is equal to $s^n(u)$ for some $u\in 1A_2^\omega$.

    For the second part, note that $100\bar{1}$ is a fixed point of both $s$ and $s^{-1}$. So $100\bar{1}\in\textbf{r}(s^na)$ and since $s^na\in C_n$, its range prefix code contains some prefix $x$ of $100\bar{1}$. Therefore 
    \[U:=xA_2^\omega\subseteq\textbf{r}(s^na).\qedhere\]
\end{proof}

The analogous statement with zeros and ones swapped holds for powers of $t$.

We now apply our ping-pong lemma (Proposition~\ref{prop:pingPongLemma}) to the submonoid generated by $s$ and $t$.
\begin{prop}
    There is a surjective idempotent-pure monoid homomorphism from $\FIM_2$ onto the inverse submonoid $S$ of $C_2$ generated by $s$ and $t$. 
\end{prop}
\begin{proof}
    We prove this using the ping-pong lemma (Proposition~\ref{prop:pingPongLemma}). Define the map
    $\phi\colon \FIM(x_1,x_2) \to S$ by $x_1 \mapsto s$ and $x_2 \mapsto t$, this is surjective by definition
    of $S$.
    Let
    \[A=0 A_2^\omega \mbox{ and } B=1A_2^\omega.\]
    Clearly $A \cap B =  \emptyset$.
    Furthermore, for $w\in A_2^\omega$ we have
    \[0w\overset{s}{\mapsto}1000w\overset{s}{\mapsto}10010w\overset{s}{\mapsto}100110w\overset{s}{\mapsto}1001110w\overset{s}{\mapsto}...\]
    and 
    \[0w\overset{s^{-1}}{\mapsto}111w\overset{s^{-1}}{\mapsto}1101w\overset{s^{-1}}{\mapsto}11001w\overset{s^{-1}}{\mapsto}110001w\overset{s^{-1}}{\mapsto}...\]
    Hence, $s^k\cdot A\subseteq B$ for all $k\in\mathbb{Z}\setminus\{0\}$. A similar computation shows that $t^k\cdot B\subseteq A$ for all $k\in\mathbb{Z}\setminus\{0\}$.

    To show that condition $(3)$ is satisfied, we need to consider the idempotents in $S$, i.e. the set
    \[\{\textbf{r}(a):a\in S\}.\]
    Consider an element $a$ of $S$, i.e.\ a word in $\{s,t,s^{-1},t^{-1}\}$. It suffices to show that $\textbf{r}(a)$ contains both some word starting with $0$ and some word starting with $1$. Without loss of generality, suppose that the first (rightmost) $n$ letters of $a$ are all either $s$ or $s^{-1}$. Since 
    \[\textbf{d}(s)=\textbf{r}(s),\]
    we have 
    \[\textbf{d}(s)=\textbf{d}(s^n)=\textbf{r}(s^n),\]
    and so in particular $0A_2^\omega\subseteq \textbf{r}(s^n)$ and $ 11A_2^{\omega} \subseteq\textbf{r}(s^n)$. Then by inductively applying Lemma~\ref{lem:ranges} and its analogue for powers of $t$, we are done.
    
    Therefore, all three conditions of Proposition~\ref{prop:pingPongLemma} are satisfied, and so $\phi $ is idempotent-pure.
\end{proof}

\begin{rem}
    Note that since free group of rank two is contained in Thompson's group $V$, it is also contained in $C_2$. However, the monoid generated by $s$ and $t$ is not a group, and therefore could not have been found by applying the ping-pong lemma for groups to $V$.
\end{rem}

\begin{cor}
    \label{cor:non-E-unitary}
    For $n\geq 2$ there is a submonoid of $C_n$ which is an idempotent-pure quotient of $\FIM_2$.
\end{cor}
\begin{proof}
    $C_2$ is a submonoid of $C_n$ for $n\geq 2$, so the monoid from the previous proposition is also contained in $C_n$.
\end{proof}
\begin{rem}
    The same technique can be used to find idempotent-pure quotients of $\FIM_k$ for every $k$ inside $C_n$. This is analogous to the fact that $V_n$ contains the free group of every rank.
\end{rem}

\bibliographystyle{amsalpha}
\bibliography{biblio}

\end{document}